\documentclass[10pt]{amsart}
\usepackage{latexsym}
\usepackage{stmaryrd}
\usepackage{amsmath}
\usepackage{epsfig}
\usepackage{graphicx}
\usepackage{eufrak}
\usepackage{dsfont}
\usepackage[english]{babel}
\usepackage{color}
\usepackage{mathabx}
\usepackage{tikz-cd} 
\usepackage{amscd}      
\usepackage{amssymb}
\usepackage{dsfont}
\usepackage{xypic}      
\LaTeXdiagrams          
\usepackage[all,v2]{xy}
\xyoption{2cell} \UseAllTwocells \xyoption{frame} \CompileMatrices
\usepackage{latexsym}
\usepackage{epsfig}
\usepackage{enumerate}

\usepackage{latexsym}
\usepackage{epsfig}
\usepackage{amsfonts}
\usepackage{enumerate}
\usepackage{mathrsfs}

\allowdisplaybreaks[3]

\newtheorem{prop}{Proposition}[section]
\newtheorem{lem}[prop]{Lemma}

\newtheorem{cor}[prop]{Corollary}
\newtheorem{thm}[prop]{Theorem}
\newtheorem{rmk}[prop]{Remark}
\newtheorem{example}{Example}

\newtheorem{defn}[prop]{Definition}

            {\nolinebreak $\Box$ \end{trivlist}}

\newcommand{\noprint}[1]{}

\renewcommand{\tilde}{\widetilde}

\newcommand{\XX}{{\mathfrak X}}

\newcommand{\zz}{{\mathbb Z}}

\newcommand{\qq}{{\mathbb Q}}

\newcommand{\cc}{{\mathbb C}}
\newcommand{\rr}{{\mathbb R}}

\newcommand{\sT}{{\mathcal T}}
\newcommand{\sD}{{\mathcal D}}

\newcommand{\sC}{{\mathcal C}}
\newcommand{\sE}{{\mathcal E}}
\newcommand{\sI}{{\mathcal I}}

\newcommand{\sP}{{\mathcal P}}

\newcommand{\sO}{{\mathcal O}}

\newcommand{\sX}{{\mathcal X}}
\newcommand{\sY}{{\mathcal Y}}
\newcommand{\sM}{{\mathcal M}}

\newcommand{\sF}{{\mathcal F}}

\newcommand{\Coh}{\mbox{Coh}}

\newcommand{\SL}{\text{SL}}
\newcommand{\PGL}{\text{PGL}}

\DeclareMathOperator{\ch}{ch}

\newcommand{\rk}{\mathop{\rm rk}}

\newcommand{\pr}{\mathop{\rm pr}\nolimits}

\newcommand{\rank}{\mathop{\rm rank}\nolimits}

\newcommand{\red}{\mathop{\rm red}\nolimits}

\newcommand{\spec}{\mathop{\rm Spec}\nolimits}

\numberwithin{equation}{subsection}

\newcommand {\mat}      [1] {\left(\begin{array}{#1}}
\newcommand {\rix}          {\end{array}\right)}

\title[Bogomolov-Gieseker inequality for normal  DM surfaces]{The Bogomolov-Gieseker inequality for tame normal surface Deligne-Mumford stacks}
\author{ Yunfeng Jiang}
\address{Department of Mathematics\\ University of Kansas\\ 405 Snow Hall 1460 Jayhawk Blvd\\Lawrence KS 66045 USA} 
\email{y.jiang@ku.edu}

\author{Promit Kundu}
\address{Institute of Mathematics\\ Shanghai Tech University\\ 393 Middle Huaxia Road\\ Pudong, Shanghai, 201210, China} 
\email{kundupromit63@gmail.com}

\begin{document}
\sloppy \maketitle
\begin{abstract}
We prove the Bogomolov-Gieseker inequality for semistable coherent sheaves on tame normal surface  Deligne-Mumford stacks. Thus, we generalize Langer's result to tame normal surface Deligne-Mumford stacks, and in particular, we obtain the  Bogomolov-Gieseker inequality for normal index-one-cover Deligne-Mumford surfaces and lci-cover Deligne-Mumford surfaces over log canonical surfaces.  We give better bounds for the Bogomolov-Gieseker inequality for simple elliptic and cusp singularities of log canonical surfaces.   As an application we construct Bridgerland stability conditions on normal  surface  Deligne-Mumford stacks and a family of Bridgeland stability conditions on a $\qq$-Gorenstein family of normal log canonical surfaces. 
\end{abstract}

\maketitle

\tableofcontents


\section{Introduction}

The main goal of this paper is to prove the Bogomolov-Gieseker inequality formula for semistable coherent sheaves on tame normal surface Deligne-Mumford stacks. 
As an application we obtain the Bridgeland stability conditions on a family of index-one-cover Deligne-Mumford stacks over KSBA stable normal log canonical surfaces. Therefore, this may apply to construct Vafa-Witten invariants for a family of log canonical surfaces.  

Let $X$ be a smooth projective surface over an algebraically closed field $\mathbf{k}$.  The Bogomolov-Gieseker inequality is an inequality formula for slope semistable torsion free coherent sheaves on $X$.  For a torsion free coherent sheaf $E$ on $X$,  let $$\Delta(E)=2\rk(E)c_2(E)-(\rk(E)-1)c_1(E)^2\geq 0$$ be the descriminant of $E$. If the  base field $\mathbf{k}$ has characteristic zero, then the   Bogomolov-Gieseker inequality  says that if $E$ is slope semistable, then 
$\Delta(E)\ge 0$.

If the base field $\mathbf{k}$ is of positive characteristic $p>0$, and $X$ is a smooth projective surface over $\mathbf{k}$,  
let $F: X\to X$ be the absolute Frobenius morphism of $X$.  A torsion free coherent sheaf $E$ is called strongly slope semistable if any Frobenius pullback $F^*E$ is slope semistable.  For a strongly slope semistable torison free coherent sheaf $E$ on $X$, the Bogomolov-Gieseker inequality 
$\Delta(E)\geq 0$ 
still holds, see \cite[Theorem 3.2]{Langer}.  In general if  $E$ is just slope semistable, the inequality has a correction term depending on the prime number $p$, see \cite[Theorem 3.3]{Langer}. 

In \cite{Langer5}, using Mumford Chern character and intersection theory on normal surfaces, Langer proved a Bogomolov-Gieseker inequality formula for normal proper surfaces.  

\begin{thm}(\cite[Theorem 0.1]{Langer5})\label{thm_Langer_normal}
Let $X$ be a normal proper surface. Then there exists an
explicit constant $C_X$, depending on the singularities and the birational equivalence class of $X$, such that for any numerically non-trivial nef Weil divisor $H$ on $X$ and any slope $H$-semistable
torsion free coherent sheaf $E$,  
$$\Delta(E)+C_X\cdot \ch^M_0(E)^2 \ge 0,
$$
where $\ch_0^M(-)$ is the Mumford Chern character defined in \cite{Langer5}.
Moreover, if $X$ has only rational Gorenstein singularities then the constant $C_X$ does not depend on the singularities.
\end{thm}

The Bogomolov inequality formula has applications to prove the existence of Bridgeland stability conditions on normal proper surfaces in \cite{Langer5}. 

In \cite{JK24},  we proved the Bogomolov-Gieseker inequality formula for smooth projective tame surface  Deligne-Mumford stacks.  Let $\Xi$ be a generating sheaf of a surface Deligne-Mumford stack $\sX$
such that its restriction to every component  $I\sX_1$ is a direct sum of locally free coherent sheaves of the same rank, where $I\sX_1\subset I\sX$ is the codimension one component of the inertia stack $I\sX$.  
Then if $E$ is a strongly modified slope semistable torsion free sheaf on $\sX$, we have 
$\Delta(E)\geq 0$.

In this paper we prove a similar result in Theorem \ref{thm_Langer_normal} for tame normal surface orbifold Deligne-Mumford stacks. A tame normal surface Deligne-Mumford stack $\sX$ is a two dimensional Deligne-Mumford stack $\sX$ such that its etale chart is normal. $\sX$ has coarse moduli space $X$ which is a normal proper surface.  For such a Deligne-Mumford surface $\sX$ and a coherent sheaf $E$ on it, we generalize the Mumford Characters $\ch^M(E)=(\ch^M_0(E), \ch^M_1(E), \ch^M_2(E))$ of Langer in \cite{Langer5} to the stack $\sX$.  Let 
$$
\Delta^M(E):=\ch_1^M(E))^2-2\ch_0^M(E)\cdot \ch_2^M(E).
$$

Let $\Xi$ be a fixed generating sheaf of $\sX$.  Out main result is:

\begin{thm}\label{thm_Bogomolov_tame_DM_intro}(Theorem \ref{thm_Bogomolov_tame_DM})
Let $\sX$ be a tame normal surface Deligne-Mumford stack. We fix a generating sheaf     $\Xi$ and a polarization $H$.  
Let E be a $(\Xi, H)$-modified semi-stable torsion free rank $r$ sheaf, then there exists an explicit constant $C_{\sX}$ depending upon the singularities and the birational equivalence class of $\sX$ such that
$$\Delta^M(E)+C_{\sX}r^2\geq 0.$$

\end{thm}

We prove Theorem \ref{thm_Bogomolov_tame_DM_intro} by a careful study of the inertia stack of $\sX$ and  Riemann-Roch theorem of  $\sX$, and then apply the intersection theory of normal Deligne-Mumford stacks.   The stack $\sX$ is a quotient stack whose Riemann-Roch theorem was proved in \cite{Edidin} and \cite{Edidin2}.

\subsection{Application}

An interesting class of normal surfaces is given by  log canonical surfaces.  These are the KSBA stable surfaces in the moduli space of general type surfaces in \cite{Kollar-Shepherd-Barron}, and \cite{Alexeev2}.
It is known that smooth surfaces can degenerate to log canonical surfaces with log canonical singularities. The normal log canonical surface singularities, except the Kawamata-log-terminal (which are finite quotient singularities), are simple elliptic and cusp singularities or their cyclic quotients.  More details can found in the classification of semi-log-canonical singularities in \cite{Kollar-Shepherd-Barron} and \cite{Jiang_virtual}. The log canonical and non-log terminal surface singularities are the only normal singularities that cause trouble when constructing the perfect obstruction theory on the KSBA moduli spaces, see \cite{Jiang_virtual}. 

Let $X$ be a normal semi-log-canonical surface, then $X$ is log canonical.  In general the surface $X$ is $\qq$-Gorenstein.  Let $\XX\to X$ be its index-one-cover Deligne-Mumford stack defined in \cite{Hacking}, \cite{Jiang_virtual}.   Then as a stack, $\XX$ is Gorenstein.  The Bogomolov-Gieseker inequality formula in Theorem \ref{thm_Bogomolov_tame_DM} applies to $\XX$. 

The Gorenstein log canonical and non-log terminal surface singularities are simple elliptic and cusp singularities, which are called minimally elliptic singularities in \cite{Laufer}. There are normal Gorenstein surface singularities.

Let $X$ be a normal Gorenstein log canonical surface. Then $X$ can only have ADE singularities and  minimally elliptic singularities.  In this case the index-one-cover Deligne-Mumford stack $\XX$ is just $X$, and we have:

\begin{thm}\label{thm_Bogomolov_DM_minimal_Elliptic_intro}(Theorem \ref{thm_Bogomolov_DM_minimal_Elliptic})
Let $X$ be a  normal Gorenstein log canonical surface.  
Let E be a $H$ semi-stable rank $r$ torsion free sheaf, then there exists an explicit constant $C_{X}$ depending upon only  the degree of the singularities such that
$$\Delta^M(E)+C_{X}r^2\geq 0.$$
\end{thm}

The constant $C_X$ has better estimate for concrete  Gorenstein log canonical singularities. 
\begin{thm}\label{thm_Bogomolov_CX_lc_singularity_intro}(Theorem \ref{thm_Bogomolov_CX_lc_singularity})
Let $E$ be a reflexive slope semi-stable rank $r$  sheaf on $X$ with one singular point. We have $C_X\leq 0$ in the following cases. Hence in the following cases $\Delta^M(E)\geq 0.$  
\begin{enumerate}
\item Rational Gorenstein singularities.
\item Minimal Elliptic singularities:  $\rank r,\ d\leq 8/r.$ 
\item T/Wahl singularities: Let $\pi:\XX \to X $ be the index one cover of the T/Wahl singularity. If $E$ is semi-stable reflexive sheaf on $X$ such that $F$ is locally free on $\XX$ then $C_X=0.$
 \end{enumerate}
\end{thm}

Our results also have application to the moduli space of torsion free semi-stable sheaves. 
\begin{cor}\label{cor_Bogomolov_moduli_space_intro}
(Theorem \ref{cor_Bogomolov_moduli_space})
Consider $\sM:=M^{ss}(2,c_1,\chi)$ the moduli space of rank $2$ torsion free semi-stable sheaves on a normal projective surface with one minimally elliptic singularity at a point $p$,  and fixed Euler characteristic $\chi$ ( note that this fixed Mumford discriminant ) with trivial determinant. Let $d\leq 11$ be the degree of the singularity. Then the following holds:
\begin{enumerate}
    \item If $c_1=0,\ \chi \geq 2\chi(\sO_X)+1,$ then $\sM$ is empty.
    \item If $c_1=0,\ 2\chi(\sO_X)=\chi$ then the closed points in $\sM$ are locally free.
    \item Assume that $X$ is Gorenstein, with $-K_X$ ample or trivial. Then, the closed points of $M^{s}(2,c_1,\chi)$ that are locally free, are smooth of dimension $Ext^1(E,E)_0=\Delta^M(E)-3\chi(\sO_X)$. In particular, $M^s(2,0,2\chi(\sO_X))$ is empty. 
\end{enumerate}
\end{cor}

\subsection{Bridgeland stability conditions}
The result in Theorem \ref{thm_Bogomolov_tame_DM_intro} can be used to construct Bridgeland stability conditions on the bounded derived category $D^b(\sO_{\sX})$ of coherent sheaves on the tame normal surface Deligne-Mumford stack $\sX$, see \S \ref{subsec_Bridgeland_stability}.

In the  paper \cite{BLMNPS}, the authors  constructed family Bridgeland stability conditions, and one can define the moduli space of relative stable objects for the Bridgeland stability condition.  Thus, relative Donaldson-Thomas invariants can be defined.  For a flat family $f: \sX\to T$ of normal  log canonical surfaces, using the Bogomolov-Gieseker inequality we construct the Bridgeland conditions for such a flat family, see \S \ref{subsec_Bridgeland_family}.

\subsection{Future direction}

 The  Bogomolov-Gieseker inequality for slope semistable torsion free coherent sheaves can be used in  the Vafa-Witten theory for projective surfaces and  surface Deligne-Mumford stacks in \cite{TT1}, \cite{JK}. The Vafa-Witten theory for surface Deligne-Mumford stacks has applications to prove the S-duality conjecture in \cite{VW} which has mirror symmetry property between the moduli spaces of $\SL_r$ and $\PGL_r$-Higgs bundles on surfaces,  see \cite{Jiang_2019}, \cite{Jiang_ICCM}, \cite{JKool}.

For a flat family $f: \XX\to T$ of normal index-one-cover Deligne-Mumford surfaces, it is interesting to study the relative Vafa-Witten invariants for such a family using the above result. 

A flat family $f: \sX\to T$ of  surfaces is called semi-log-canonical if every fiber surface contains only semi-log-canonical singularities. This is the families in the KSBA moduli space of general type surfaces or log general type surfaces.  Strictly semi-log-canonical surfaces are non-normal.   We hope to return to the Bogomolov-Gieseker inequality formula for non-normal surfaces, or non-normal surface Deligne-Mumford stacks.

\subsection{Outline}

Here is the short outline of the paper.  In \S \ref{sec_preliminaries} we review the basic knowledge of tame Deligne-Mumford stacks.  We develop the intersection theory of normal surface Deligne-Mumford stacks.  We prove the Bogomolov-Gieseker inequality for normal surface Deligne-Mumford stacks in \S \ref{sec_Bogomolov}.  Finally in \S \ref{sec_Bridgeland} we construct the family of Bridgeland stability conditions using the Bogomolov-Gieseker inequality. 

\subsection{Convention}

We work over an algebraic closed field $\mathbf{k}$. For Deligne-Mumford stacks, we follow the references \cite{LMB} and \cite{Stack_Project}.

\subsection*{Acknowledgments}
Y. J. and P. K. would like to thank E. Macri for his interest and valuable discussions. 
Y. J.  is partially supported by  NSF DMS-2401484, and the Black Babcock Professorship Fund from University of Kansas. We have used AI for finding references and sharpening some results in Section 3.

\section{Preliminaries on normal tame Deligne-Mumford stacks}\label{sec_preliminaries}

In this section we review the modified semistability for tame normal  Deligne-Mumford surfaces. We also review the intersection theory on   tame normal  Deligne-Mumford surfaces.

\subsection{Notations}\label{sbsec_notations}

We fix some notations for a Deligne-Mumford stack $\sX$ over an algebraically closed field $\mathbf{k}$.  The Deligne-Mumford stack $\sX$  is called $tame$, if  the stabilizer groups  of the Deligne-Mumford stack $\sX$ are all linearly reductive groups. Equivalently this means the order of the stabilizer group at any geometric point of $\pi: \sX\to X$ is relatively prime to $p$. Also in this article, the Deligne-Mumford stack $\sX$ is a normal stack with a normal proper coarse moduli space with generic trivial stabilizer. \par 
Let $\sX$ over a field $\mathbf{k}$ (algebraically closed) be a separated proper tame Deligne-Mumford stack. In particular, assume $\pi:\sX \to X$ is the coarse moduli space which is a proper (possibly non-projective) variety. 
\begin{defn}
We say $\sX$ over $\mathbf{k}$ is normal if there exists a normal \'etale cover $f:U\to \sX$ over $k.$
\end{defn}
Let $\sI$ be the index set of the components of the inertia stack 
$I\sX$ such that
$$I\sX=\bigsqcup_{g\in\sI}\sX_g.$$
The index set $\sI$ consists of conjugacy classes $(g)$ of the local stacky group $G$ of $\sX$. 
We always use $\sX_0=\sX$ to represent the trivial component.  For example if $\sX=[Z/G]$ is a global  quotient stack, where $Z$ is a quasi-projective scheme and $G$ is a diagonalisable group scheme acting linearly on $Z$, then 
$I\sX=\bigsqcup_{(g)}[Z^g/C(g)]$ where $(g)\in G$ represent the conjugacy classes of the geometric points in $G$ that fix geometric points in $Z$ denoted by $Z^g$ and $C(g)$ represent the centraliser of $g\in G$. Any component $\sX_g\subset \sX$ in the inertia stack $I\sX$ is a closed substack of $\sX$ which is isomorphic to $[Z^g/C(g)]$. The scheme $Z^g$ embeds in $Z$ which is equivariant under the action of $C(g)$ (as a subgroup of $G$) and $G$ respectively which explains the component of inertia being a closed substack.
We denote by $I\sX_i\subset I\sX$ be the substack of $I\sX$ consisting of components $\sX_g$ such that their codimension in $\sX$ is $i\leq d$, where $d=\dim(\sX)$.
Let $\pr: I\sX\to \sX$ be the map from the inertia stack $I\sX$ to $\sX$. 

Next we have the following.
\begin{lem}
If $\sX$ is smooth then $I\sX$ is smooth.  
\end{lem}
\begin{proof}
It is enough to test smoothness \'etale locally at geometric points. Indeed $\sX$ \'etale locally at a closed point $x: \spec\mathbf{k} \to \sX$ admits an \'etale cover 
$$f:U\to [U/G_{x}],$$ 
where $U$ is an affine smooth $\mathbf{k}$ scheme and $G_x$ is the stabilizer at the closed point.  Thus $I\sX$ admits an \'etale cover of the form $$\bigg[\bigsqcup_{g\in G_x}\ U^g\ /\ G_x\bigg].$$ Here $U^g$ is the fixed point subscheme of $U$ under the automorphism induced by $g\in G_x.$ Also $G_x$ acts on the disjoint union via conjugation. Note that $G_x$ being linearly reductive and $U$ being smooth, we conclude that $U^g$ is smooth. This concludes the result.
\end{proof}
We have the next result whose proof is immediate and follows the same set of ideas as above and we skip the proof.
\begin{lem}
The coarse moduli space $X$ is a normal variety.    
\end{lem}
\begin{rmk}
If $\sX$ is a normal tame stacky Deligne-Mumford surface then $I\sX_1,\ I\sX_2$ may not be normal. In particular the only singular component which is always normal has codimension $0$.  Under the assumption that the Deligne-Mumford stack is an orbifold, we note that only the main component of the inertia stack is always normal and hence singular.\par

The next examples will show that the  inertia components of codimension $1$ and $2$ can be highly singular. This fact is controlled by the geometry of the local group action and the scheme on which it acts. The codimension $2$ components are fat points which have nilpotents, and the codimension $1$ twisted sectors can fail to be pure of dimension $1$ even if the $g\in G$ is an element of the semi-simple conjugacy class. In such cases we end up with embedded points in our twisted sectors.
\end{rmk}

\begin{example}
Consider the surface Deligne-Mumford stack 
$$\bigg[\frac{\spec(\mathbf{k}[x,y,z]/(xy-z^2))}{\mu_2}\bigg]$$ 
where the action is given by the non trivial element $\zeta \in \mu_2,$ as follows
$$\zeta.(x,y,z):=(x,y,-z).$$ The action of the identity is the same. Note that $xy-z^2$ is invariant under this action. In the inertia stack description, identity corresponds to the main component. The twisted sector is computed by calculating the moving ideal, $I_{mov}:=(x-\zeta.x,\ y-\zeta.y,\  z-\zeta.z,\  xy-z^2)$ which gives the twisted sector. It is easy to see that the twisted sector is given by 
$$\bigg[\frac{\spec(\mathbf{k}[x,y]/(xy))}{\mu_2}\bigg]$$ 
which corresponds to a trivial gerbe over the pair of straight lines which is a singular curve and hence non-normal. Because $S_1$ property is satisfied, these are CM curves.\par
The stack is normal as the stack admits an \'etale covering by a normal surface, with the isolated singular point corresponding to the origin. This is a local model for $A_1$ singularity for normal surface Deligne-Mumford stacks.
\end{example}
Next we have another example, 
\begin{example}
Consider the same as above, but define the $\mu_2$ action as follows, $$\zeta.(x,y,z)=(-x,-y,z).$$ In this case the $I_{mov}:=(x,y,xy-z^2).$ The twisted sector is given by $$\bigg[\frac{\spec(\mathbf{k}[z]/(z^2))}{\mu_2}\bigg]$$ 
which is a stacky fat point, a trivial gerbe over the fat point $spec\ (\mathbf{k}[z]/z^2).$
\end{example}
\subsection{Modified stability}\label{BGF}
Assume from now on for the rest of the paper $\sX$ is a tame DM orbifold.
\begin{defn}\label{defn_generating_sheaf}
A locally free sheaf $\Xi$ on $\sX$ is $\pi$-very ample if  for every geometric point of $\sX$ the representation of the stabilizer group at that point contains every irreducible representation of the stabilizer group.  We call $\Xi$ a generating sheaf. Such a vector bundle always exists for smooth quotient Deligne-Mumford stacks.
\end{defn}
\begin{rmk}
We say a  generating sheaf $\Xi$ on $\sX$  satisfying Condition $(\star)$ if its restriction on any component in $I\sX_1$ is a sum of  locally free sheaves of  the same rank  as in \cite[Proposition 3.18]{Nironi}. Existence of such a generating sheaf ensures equivalence of ordinary slope semi-stability and modified semi-stability. Using the techniques of \cite{Mathur} we derive the following result.
\end{rmk}
\begin{thm}[Existence of a codimension-one balanced generating sheaf]
Let $\sX$ be a separated normal tame Deligne--Mumford surface over an
algebraically closed field, with generically trivial stabilizer. Then
$\sX$ admits a generating locally free sheaf $\Xi$ satisfying
Condition~$(*)$: for every one-dimensional component
\[
\mathcal{Z}\subset I\sX_1,
\]
the eigensheaves in the decomposition of
\[
\operatorname{pr}^{*}\Xi\big|_{\mathcal{Z}}
\]
with respect to the tautological finite-order automorphism have equal rank.   
\end{thm}

From now on, we will focus on the case of proper tame surface Deligne-Mumford orbifolds. Before that, we have an important remark.
\begin{rmk}
Let $\sX$ be a singular Artin stack in characteristic $0.$ Then there exists a canonical resolution of singularities (in the category of stacks) such that $f:\sY \to \sX$ is a representable proper birational map with $\sY$ non-singular. Similarly for tame stacky surfaces we can use the classical methods of Abhyankar and Zariski to construct a resolution of singularity as above.\par  Such a resolution is obtained by constantly applying blowing up on stacky smooth centers and normalization. Note that such a resolution of singularity is obtained via stacky blow up and normalization which does not add new stabilizers in the resulting stack at each step of the process. Thus we end up with a representable map. But the coarse moduli of such a non-singular stack may not be smooth.\par In order to achieve smoothness of both, we use the \textit{destackifiation} methods of Bergh and Rydh. Such a process involves stacky blow ups followed by root stacks. In particular the exceptional divisors are not projective bundles of the centers but are weighted projective bundles. In particular such resolutions in the stacky level are not representable maps.
\end{rmk}
The next theorem is important for our purpose.
\begin{thm}\label{Res}
There exists a resolution $f: \sY\to \sX$ of singularities for a proper surface Deligne-Mumford stack $\sX$ such that  $\sY$ is a tame smooth projective surface Deligne-Mumford stack.
\end{thm}
\begin{proof}
Consider the proper coarse moduli space $X$ and using Chow's lemma for schemes, we obtain a projective normal variety $\hat f:Y\to X$ where $\hat f$ is proper and birational.\par
Consider $\sY':=Y\times_{X}\sX$ and denote by $f':\sY'\to \sX$ the base change map which is birational, proper and representable. Using tameness of $\sY'$ we also have that $Y$ is the coarse moduli space for $\sY'.$\par

Next we employ a resolution of singularities for surface tame Deligne-Mumford  stack $\sY'$ and denote the projective birational representable map by $f:\sY \to \sY'$ obtained via resolution of singularities.\par

Here by projectivity we have $f$ is proper and there exists an $f-$ ample line bundle $L$ on $\sY.$\par 

From the tameness assumption some power of $L$ descends on the coarse moduli.
Note that $\sY$ is smooth. We denote by $f''$ the map induced on their coarse moduli spaces. Denote the coarse moduli maps by $\pi_{\sY}$ and $\pi_{\sY'}$ respectively. Note that both are proper surjective maps in the category of algebraic stacks.\par

In order to prove $f''$ is projective we have to argue that it is proper and an existence of an $f''-$ ample line bundle on the coarse moduli space of $\sY.$ Properness is obtained by descent of properness along proper surjective maps. Descent of some power of line bundle $L$ gives us the $f''-$ ample line bundle making the map projective. Since $Y$ is projective, the coarse moduli space for $\sY$ is also projective. Thus, we obtain a smooth projective Deligne-Mumford stack $\sY$ as a resolution of singularity of a proper stacky surface.
\end{proof}

\subsection{Intersection theory on Normal surface Deligne-Mumford stacks}
In this section, we introduce Mumford's intersection theory on the normal projective Deligne-Mumford stack $\sX.$ Before doing so, we prove a version of Zariski's Main Theorem which will be instrumental in carrying forward Mumford's construction in our setting.\par 

\begin{thm}\label{Theorem ZMT}
Let $f:\sY \to \sX$ be a representable proper birational map from a smooth Deligne-Mumford stack to a normal Deligne-Mumford stack. Then for any $y: \spec\  \mathbf{k}\to \sX,\ f^{-1}(y)$ is connected substack.  
\end{thm}
\begin{proof}
Consider an etale cover of $\sX$ by a normal variety $U$ and consider the fiber product, $\sY\times_{\sX} U $ which is a smooth scheme because of the representability of $f.$ The induced map is a base change. Hence $f$ is projective and birational. Using Zariski's Main Theorem for projective birational map for normal varieties and using the surjectivity of the \'etale covers we conclude our result.
\end{proof}
Let $\sX$ be a proper surface and $f:\sY \to \sX$ be a resolution of singularity where $\sY$ is a regular Deligne-Mumford stack over $\mathbf{k}$.\par

Then we define the Mumford pullback of Weil divisors on $\sX$ as, 
$$f^{*}:Z_1(\sX)_{\mathbb{Q}}\to Z_1(\sY)_{\mathbb{Q}}.$$\par
We briefly recall the idea of such a construction. Let $\sE_i,i=1,\ldots ,n$ be the exceptional divisors obtained from the resolution of singularities. The intersection matrix $(\sE_i\cdot  \sE_j )_{i,j}$ is a negative definite matrix using Theorem \ref{Theorem ZMT}. 
This implies that there is a unique pullback defined for a Weil divisor $\sD$ with $a_i\in \mathbb{Q}$ such that the following holds,
$$f^{*}[\sD]=\overline{f^{-1}[\sD|_{\sX_{reg}}]}+\sum_{i=1}^{n}a_i\sE_i.$$
Here $\overline{f^{-1}[\sD|_{\sX_{reg}}]}$ refers to the strict transform of the Weil divisor restricted to the regular open substack of $\sX.$\par
For $\sD$ Cartier we define it to be $f^{*}[\sD]=[f^{*}(\sD)].$
The above morphism descends to the level of Chow groups which we express as,
$$f^{*}:A_1(\sX)_{\mathbb{Q}}\to A_1(\sY)_{\mathbb{Q}}.$$\par
We define the Mumford intersection product as
\[
A_{1}(\sX) \otimes A_{1}(\sX) \to A_{0}(\sX)_{\mathbb{Q}}
\]
by the formula
\[
\alpha \cdot \beta = f_{*}(f^{*}\alpha \cdot f^{*}\beta).
\]
Note that because we have finitely many singular points in codimension 2, there exist $N>0$ such that $$1/N(A_{0}(\sX))\subset A_{0}(\sX)_{\mathbb{Q}}.$$ Such a number can be taken to be the product of determinants of all intersection matrices corresponding to the singularities.\par
\subsection{Ample-nef diviors on $\sX$}
We say that an $\mathbb{R}$-Weil divisor $H'$ on $\sX$ is nef if for every closed curve $\sC \subset \sX$ we have $H' \cdot \sC \ge 0$. We say that an $\mathbb{R}$-Weil divisor $H'$ is numerically ample if for every closed curve $\sC \subset \sX$ we have $H' \cdot \sC > 0$ and $H'^{2} > 0$.\par 
\begin{thm}
Every proper surface Deligne-Mumford stack $\sX$ admits a numerically ample Weil divisor.
\end{thm}
\begin{proof}
From \cite{Langer5}, \cite{Langer0} we know that every proper normal surface $X$ has a numerically ample Weil divisor.\par 

Consider $\pi:\sX \to X$ the coarse moduli map. Using the fact that this is a finite map and $\sX$ being normal stack and $X$ being a normal surface,
$H,$ say an ample line bundle on $X$ can be pulled back to a Weil divisor. Using adjunction formula and Kleiman crietrion, it is easy to see that $\pi^*H$ is numerically ample.  Rest of the proof follows Lemma 1.1 in \cite{Langer5}. We obtain $\pi^*H$ as a numerically ample Weil divisor on $\sX.$
\end{proof}

\begin{thm}
Hodge Index Theorem holds for tame surface Deligne-Mumford stacks.
\end{thm}
\begin{proof}
This holds from the fact that Hodge Index theorem is true for smooth projective tame Deligne-Mumford stacks. Passing onto the resolution we obtain the result from the fact that $NS(\sY)_{\mathbb{R}}\to NS(\sX)_{\mathbb{R}}$ is injective and a negative definite form restricts to a negative definite form on $f^{*}(\pi^*H)^{\perp}$. 
\end{proof}
\begin{rmk}
Hodge Index theorem becomes relevant later in the application of constructing Bridgeland stability.
\end{rmk}

\section{Bogomolov-Gieseker inequality}\label{sec_Bogomolov}

In this section we define the Mumford Chern character for tame normal Deligne-Mumford surfaces, and prove the Bogomolov-Gieseker inequality.

\subsection{Mumford Chern characters on a proper tame Deligne-Mumford surface}
We follow \cite{Langer5} for this section. Let $\sX$ be a normal Deligne-Mumford stack of dimension $2$. The aim of this subsection is to define the Chern characters 
$$\ch^{M}_{i} : K_{0}(\sX) \to A_{n-i}(\sX)_{\mathbb{Q}}$$ 
for $i = 0,1$.

Embedding $j : \sX_{\text{reg}} \hookrightarrow \sX$ of the regular locus induces the restriction homomorphism $j^{*} : A_{*}(\sX) \to A_{*}(\sX_{\text{reg}})$. By normality of $\sX$ the closed subset $Y = \sX \setminus \sX_{\text{reg}} \subset \sX$ has codimension $2$ and hence the exact sequence
\[
A_{*}(Y) \to A_{*}(\sX) \to A_{*}(\sX_{\text{reg}}) \to 0
\]
shows that $j^{*}$ is an isomorphism on the Chow groups of $1$- and $2$-cycles. So for any class $\alpha$ in the Grothendieck group $K_{0}(\sX)$ of coherent sheaves on $\sX$, we can define $\ch_{M}^{0}(\alpha)$ and $\ch_{M}^{1}(\alpha)$ by setting
\[
\ch^{M}_{i}(\alpha) := (j^{*})^{-1} \bigl( \ch^{i}(j^{*}\alpha) \cap [\sX_{\text{reg}}] \bigr)
\]
Let us assume $\sX$ is a tame orbifold.\par 
Following \cite{Edidin2} the Riemann-Roch theorem was proved for quotient stacks. In our case, any tame normal surface Deligne-Mumford stack is a global quotient stack and hence their result is applicable in our case. We recall Theorem 5.5 in \cite{Edidin2} and get a functor which varies covariantly with proper morphisms of quotient stacks. The Riemann Roch theorem stands as an isomorphism,
$$\tau_{I\sX}:K_{0}(\sX) \to A_{*}(I\sX)=A_{*}(\sX)_{\mathbb Q}\bigoplus A_{*}(I\sX_{\psi\neq 1}),$$ 
where 
$I\sX_{\psi\neq 1}=\bigoplus_{\psi\neq 1}\sX_{\psi}$. 
We denote $(\tau_{I\sX}(\alpha))_{0}$ the image of $\tau_{I\sX}$
on the main component for a given $\alpha\in K_{0}(\sX)$. We denote by $[(\tau_{I\sX}(\alpha))_0]_{\dim i}$ for the component in $A^i(\sX)_\mathbb{Q}.$ Here the identity component is tensored with $\mathbb{Q}.$ Also $K_0(\sX)_{\Lambda}, A_{*}(I\sX_{\psi})_{\Lambda}$ are denoted without the subscripts. Here $\Lambda=\mathbb{Q}(\mu_{\infty}).$ The components $(\tau_{I\sX}(\alpha))_{\psi\neq 1},$ are the twisted todd characters corresponding to the semi-simple conjugacy classes $\psi_{\neq 1}\in G$ of the group action coming from the description of the quotient stack $\sX:=[Z/G]$. Note that these can be highly singular twisted sectors of dimension $\leq 1.$ \par 
Then, the 
Mumford's Chern character, in our case, is given as
$$\ch^M=(\ch^M_{\sX},\ch^M_{\psi}): K_0(\sX)\to A_{*}(I\sX)$$ so that for any $\alpha \in K_{0}(\sX)$ it satisfies the Riemann-Roch formula
\begin{equation}
\begin{aligned}
(\tau_{I\mathcal X}(\alpha))_0
={}& \operatorname{ch}_0^M(\alpha)[\mathcal X] \\
&+ \left(
\operatorname{ch}_1^M(\alpha)
-\frac{\operatorname{ch}_0^M(\alpha)}{2}K_{\mathcal X}
\right) \\
&+ \operatorname{ch}_2^M(\alpha)
-\frac{1}{2}\operatorname{ch}_1^M(\alpha)\cdot K_{\mathcal X} \\
&+ \operatorname{ch}_0^M(\alpha)
\left[
(\tau_{I\mathcal X}(\mathcal O_{\mathcal X}))_0
\right]_{\dim 0}.
\end{aligned}
\end{equation}
In the above formula, $\ch^M_{\psi_i}$ for $\psi_i=1,..,k$  (the semi-simple conjugacy classes that appear in the Inertia stack) denote the Chern characters for singular twisted sectors. We let  $\ch^{M}_{\sX}=(\ch^M_0,\ch^M_1,\ch^M_2)$ to be the Mumford Chern character as in \cite{Langer5}. We define $\ch^M_2(\alpha)$ as a solution to the above equation by rearranging. Hence one obtains,
\begin{equation}
\begin{aligned}
\operatorname{ch}_2^M(\alpha)
={}&
\left[
(\tau_{I\mathcal X}(\alpha))_0
\right]_{\dim 0} \\
&+ \frac{1}{2}
\operatorname{ch}_1^M(\alpha)\cdot K_{\mathcal X} \\
&- \operatorname{ch}_0^M(\alpha)
\left[
(\tau_{I\mathcal X}(\mathcal O_{\mathcal X}))_0
\right]_{\dim 0}.
\end{aligned}
\end{equation}

Next we prove the following fact. Denote the natural morphism 
$$\phi: K^0(\sX)\to K_0(\sX)$$ that assigns a coherent sheaf to a vector bundle.
In this case, we have the following. Here $\ch$ is the usual Chern character for vector bundles. We just need to focus on the main component of the inertia stack.

\begin{thm}
$$\ch^M_{\sX}(\phi(\alpha))=\ch(\alpha)\cap [{\sX}].$$    
\end{thm}
\begin{proof}
It is enough to prove the result for the main component. For the twisted sectors the same proof follows.\par 
We focus on proving the result on the main component, which boils down to showing,
$$\ch_2(\alpha)\cap [\sX]=(\ch^M_{2}(\phi(\alpha))).$$ Here $\ch_2$ denotes the second component of the usual Chern character and $\ch^M_2(\phi(\alpha))$ denotes the second Mumford Chern character restricted to the main component. $\ch_1$ is defined previously from which it follows that $\ch_1^M(\phi(\alpha))=\ch_1(\alpha)\cap [\sX]$ as this is a Cartier divisor.\par 
Note that for a locally free sheaf $\ch_1(\alpha)$ is a Cartier divisor where as $K_{\sX}$ is a strictly Weil divisor.
Using \cite{Edidin2} and the module property of Riemann-Roch we have $\tau_{\sX}   (\phi(\alpha)):=(\tau_{I\sX}(\alpha))_0$
$$\tau_{\sX}(\phi(\alpha))=\ch(\alpha)\cap \tau_{\sX}(\sO_{\sX}).$$
From \cite[Ch II, (2.3)]{BFM} one obtains $\tau_{{\sX}}(\sO_{\sX})=(\tau_{\sX}(\sO_{\sX})_0,-1/2K_{\sX},[\sX]).$ Note that the degree of the zero cycle, $\tau_{\sX}(\sO_{\sX})_0$ equals $\chi^M(\sX,\sO_{\sX})[x]$(Definition \ref{defn_singular_orbifold_contribution}). Here $[x]$ is the class of a point in $A_{0}(\sX)$ upto numerical equivalence.
Expanding the right hand side one obtains,
$$(\ch_0(\alpha)+\ch_1(\alpha)+\ch_2(\alpha))\cap (\tau_{\sX}(\mathcal{O}_{\sX})_0-1/2K_{\sX}+[\sX]).$$ Denote $\ch_0(\alpha):=r\in \mathbb{Z}.$
Thus,
\begin{align*}
&\ch_2(\alpha)\cap [\sX]\\
&=\tau_{\sX}(\phi(\alpha))-(r \tau_{\sX}(\mathcal{O}_{\sX})_0-r/2K_{\sX}+r[\sX]-1/2(\ch_1(\alpha)\cap K_{\sX})+\ch_1^M(\phi(\alpha))).
\end{align*}
The proof is accomplished by observing that $\phi$ is isomorphism on the regular part and hence we have $(\ch_1(\alpha)\cap K_{\sX})=\ch_1^M(\phi(\alpha)).K_{\sX}$ as intersecting with Cartier divisor gives the same intersection product as Mumford's method.
\end{proof}
In the following we introduce the orbifold correction term to the construction of Bogomolov Inequality given by the contribution of the twisted sector. 

\begin{defn}\label{defn_singular_orbifold_contribution}
Let $\sX$ be a tame normal Deligne-Mumford surface, and $E$ a coherent sheaf on $\sX$. 
We define the twisted contribution term for $E$ as 
$$\chi^{tw}(\sX,E):=\sum_{\psi\neq 1}\int_{I\sX_{\psi\neq 1}}(\tau_{I\sX}(E))_{\psi}.$$ 
Let $\chi_{S}^{tw}(\sX,E)$ denote the singular orbifold contribution in the above sum such that $\sX_{\psi\neq 1}$ is a singular Deligne-Mumford stack.
\end{defn}
For a coherent sheaf $E$ on $\sX$, we denote by
\[
\chi_0^M(\sX,E)
:=
\int_{\sX}
\bigl(\tau_{I\sX}(E)\bigr)_0
\]
the contribution of the identity component
$\sX\subset I\sX$ to the Riemann--Roch formula.
Thus
\[
\chi(\sX,E)
=
\chi_0^M(\sX,E)
+
\chi^{\mathrm{tw}}(\sX,E),
\]
and hence
\[
\chi_0^M(\sX,E)
=
\chi(\sX,E)
-
\chi^{\mathrm{tw}}(\sX,E).
\]

For a zero-dimensional coherent sheaf $Q$ on $\sX$,
we set
\[
\ell_{\sX}^M(Q)
:=
\int_{\sX}
\bigl(\tau_{I\sX}(Q)\bigr)_0.
\]
We give the expressions for the chern characters of the twisted sector contribution. Let the codimension $1$ twisted sectors be given by $\mathcal{C}_i$ with generic stabilizer given by $ G_i.$ Let $g\in G_i$ be the chosen cyclic generator and let $g$ act on $E_i^{\lambda}$ ( the decomposition of the sheaf $E|_{\mathcal{C}_i}$ into weight spaces) by the character $\chi_{\lambda}\in \mathbb{C}.$ Then using \cite{Edidin2} we have the following expression,
\label{eq:singular} $$\sum_{i}\sum_{i, \lambda \neq 1} \chi_{\lambda} \left[ \deg_{\sC_i}(E_i^\lambda) + \operatorname{rank}(E_i^\lambda) \chi(\sC_i, \mathcal{O}_{\sC_i}) \right].$$

The following is the contribution of the codimension $2$ orbifold contribution given by,
$$\sum_{j} \frac{\operatorname{length}(\sO_{\mathcal{P}_j})}{|\operatorname{Aut}(\mathcal{P}_j)|} \sum_{g \neq 1} \operatorname{Tr}\left(g \;\Big|\; H^0(\mathcal{P}_j, E|_{\mathcal{P}_j})\right).$$

Here $\mathcal{P}_j$ denote the fat points and $\operatorname{Tr}$ expresses the trace of the automorphism induced by $g.$ The above contributions represent the sum $\sum_{\psi\neq 1}\int_{I\sX_{\psi\neq 1}}(\tau_{I\sX}(E))_{\psi}.$\par 

The next theorem will be instrumental in the proof of Bogomolov Inequality. Denote the discriminant of a torsion free sheaf $E$ of rank $r$ by 
$$\Delta^M(E):=(\ch_1^M(E))^2-2r\ch_2^M(E).$$ 
By taking degree of the previous expression we obtain the following,
\begin{thm}

Let $\sX$ be a proper tame normal Deligne--Mumford
surface and let $E$ be a torsion-free coherent sheaf of rank $r$.
Then
\[
\chi_0^M(\sX,E)
=
\int_{\sX}\operatorname{ch}_2^M(E)
-\frac{1}{2}\int_{\sX}\operatorname{ch}_1^M(E)\cdot K_{\sX}
+r\chi_0^M(\sX, \sO_{\sX}).
\]
Consequently,
\begin{equation}
\label{mumford discriminant}
\begin{aligned}
\int_{\sX}\Delta^M(E)
={}&
\bigl(\operatorname{ch}_1^M(E)\bigr)^2
-r\operatorname{ch}_1^M(E)\cdot K_{\sX}  \\
&-2r\Bigl(
\chi_0^M(\sX,E)
-r\chi_0^M(\sX,\mathcal{O}_{\sX})
\Bigr).
\end{aligned}
\end{equation}
\end{thm}\label{thm:RR-discriminant}

\begin{proof}
By the definition of the Mumford Chern character from the
identity component of the Riemann--Roch transformation, we have
\[
\chi_0^M(\sX,E)
=
\int_{\sX}\operatorname{ch}_2^M(E)
-\frac{1}{2}\operatorname{ch}_1^M(E)\cdot K_{\sX}
+r\chi_0^M(\sX,\mathcal{O}_{\sX}).
\]
Solving for $\operatorname{ch}_2^M(E)$ and using
\[
\Delta^M(E)
=
\bigl(\operatorname{ch}_1^M(E)\bigr)^2
-2r\operatorname{ch}_2^M(E)
\]
gives the required formula.
\end{proof}

\subsection{Bogomolov-Gieseker Inequality}
In this section we prove the Bogomolov inequality.  
We first note that a tame proper normal Deligne-Mumford surface stack is a quotient stack by \cite{Mathur}. This implies the stack $\sX$ admits a generating sheaf given by $\mathcal{E}.$ We define semistability with respect to the polarization, $\mathcal{E},\pi^*H.$\par

The following theorem is crucial.
\begin{thm}
Let $f:\sY\to\sX$ be the resolution of singularity given by a projective birational morphism $f.$ Let $E$ be a torsion free sheaf on $\sX$ which is modified semi-stable with respect to semi-stable with respect to the polarization $\mathcal{E},\pi^*H.$ Then $F:=(f^*E)^{**},$ the reflexive pullback is modified semi-stable with respect to $f^{*}\mathcal{E},f^*\pi^*H.$
\end{thm}
\begin{proof}
The proof follows the same as that for normal surfaces. The choice of the generating sheaf enables the same proof to stay valid.     
\end{proof}
The next theorem is useful for the main result and we list it here,
\begin{thm}
Every tame surface Deligne-Mumford stack admits a minimal resolution.    
\end{thm}
\begin{proof}
Choose an etale cover $p:U\to \sX.$ The proof proceeds by constructing the minimal resolution over the etale cover and using the fact that under etale base change minimal resolution commutes.\par 
Uniqueness of minimal resolutions gives us the cocycle condition on $U\times_{\sX}U\times_{\sX}U.$ The construction of the minimal resolution follows from etale descent.
\end{proof}

Now we prove our main Bogomolov inequality  theorem. The technique follows from \cite{Langer0}.  We divide it into two small sections. 
\subsubsection{Local comparison under a resolution}
\label{subsec:local-comparison}
Before proving the Bogomolov--Gieseker inequality, we establish
a comparison result for the discriminant under a resolution of
singularities.

Let
\[
f:\mathcal{Y}\longrightarrow\sX
\]
be the representable projective birational resolution fixed above,
where $\mathcal{Y}$ is a smooth tame Deligne--Mumford surface.
Let $E$ be a reflexive coherent sheaf of rank $r$ on $\sX$,
and set
\[
F:=(f^*E)^{**}.
\]
Since $\mathcal{Y}$ is a smooth surface, $F$ is locally free.

Put
\[
Q_F:=R^1f_*F,
\qquad
Q_{\mathcal{O}}:=R^1f_*\mathcal{O}_{\mathcal{Y}}.
\]
Both $Q_F$ and $Q_{\mathcal{O}}$ are zero-dimensional coherent
sheaves supported on the singular locus of $\sX$.

For a zero-dimensional coherent sheaf $Q$ on $\sX$, define
its Mumford length by
\[
\ell_{\sX}^M(Q)
:=
\int_{\sX}
\bigl(\tau_{I\sX}(Q)\bigr)_0,
\]
where $(\tau_{I\sX}(Q))_0$ denotes the component of the
Riemann--Roch class supported on the identity component
\[
\sX\subset I\sX.
\]
Equivalently,
\[
\ell_{\sX}^M(Q)
=
\chi(\sX,Q)
-
\chi^{\mathrm{tw}}(\sX,Q).
\]
In particular,
\[
\ell_{\sX}^M(Q)\geq 0.
\]

If
\[
[U/G]\longrightarrow\sX
\]
is an étale quotient chart containing the support of $Q$, then
\[
\ell_{\sX}^M(Q)
=
\frac{1}{|G|}
\ell_U(Q|_U).
\]

\begin{lem}\label{lem:relative-discriminant}
With the notation above, let
\[
c_1(f,F)
:=
\operatorname{ch}_1^M(F)
-
f^*\operatorname{ch}_1^M(E).
\]
Then
\[
\begin{aligned}
\int_{\mathcal{Y}}\Delta^M(F)
-
\int_{\sX}\Delta^M(E)
={}&
2r\,\ell_{\sX}^M(Q_F)
-
2r^2\,\ell_{\sX}^M(Q_{\mathcal{O}})\\
&+
c_1(f,F)^2
-
r\,c_1(f,F)\cdot K_{\mathcal{Y}}.
\end{aligned}
\label{eq:relative-discriminant}
\]
\end{lem}

\begin{proof}
Since $E$ is reflexive and $f$ is an isomorphism away from a
codimension-two subset, we have
\[
f_*F=E.
\]
Moreover, since the fibers of $f$ have dimension at most one,
\[
R^if_*F=0
\qquad\text{for all }i\geq 2.
\]
Therefore, in $G_0(\sX)$,
\[
[Rf_*F]=[E]-[Q_F].
\]
Similarly,
\[
[Rf_*\mathcal{O}_{\mathcal{Y}}]
=
[\mathcal{O}_{\sX}]-[Q_{\mathcal{O}}].
\]

Recall that
\[
\chi_0^M(\sX,E)
:=
\int_{\sX}
\bigl(\tau_{I\sX}(E)\bigr)_0.
\]
The Riemann--Roch transformation for quotient
Deligne--Mumford stacks is covariant with respect to proper
morphisms. Thus
\[
(If)_*\tau_{I\mathcal{Y}}(F)
=
\tau_{I\sX}(E)
-
\tau_{I\sX}(Q_F).
\]

Since $f$ is representable, a non-trivial stabilizer element on
$\mathcal{Y}$ cannot map to the identity stabilizer element on
$\sX$. Hence the inverse image under $If$ of the identity
component of $I\sX$ is the identity component of
$I\mathcal{Y}$. Restricting the preceding equality to the identity
components and taking degrees, we obtain
\[
\chi_0^M(\mathcal{Y},F)
=
\chi_0^M(\sX,E)
-
\ell_{\sX}^M(Q_F).
\]
Similarly,
\[
\chi_0^M(\mathcal{Y},\mathcal{O}_{\mathcal{Y}})
=
\chi_0^M(\sX,\mathcal{O}_{\sX})
-
\ell_{\sX}^M(Q_{\mathcal{O}}).
\label{eq:chi-O}
\]

By Theorem~\ref{thm:RR-discriminant}, we have
\[
\begin{aligned}
\int_{\sX}\Delta^M(E)
={}&
\bigl(\operatorname{ch}_1^M(E)\bigr)^2
-
r\operatorname{ch}_1^M(E)\cdot K_{\sX}\\
&-
2r\Bigl(
\chi_0^M(\sX,E)
-
r\chi_0^M(\sX,\mathcal{O}_{\sX})
\Bigr).
\end{aligned}
\label{eq:disc-RR-X}
\]
The same formula holds on $\mathcal{Y}$.

Write
\[
D:=c_1(f,F).
\]
Then
\[
\operatorname{ch}_1^M(F)
=
f^*\operatorname{ch}_1^M(E)+D.
\]
Since $D$ is supported on the exceptional locus, the defining
property of the Mumford pullback gives
\[
f^*\operatorname{ch}_1^M(E)\cdot D=0.
\]
It follows that
\[
\bigl(\operatorname{ch}_1^M(F)\bigr)^2
-
\bigl(\operatorname{ch}_1^M(E)\bigr)^2
=
D^2.
\label{eq:c1-square-difference}
\]

Moreover, by the projection formula,
\[
f^*\operatorname{ch}_1^M(E)\cdot K_{\mathcal{Y}}
=
\operatorname{ch}_1^M(E)\cdot K_{\sX}.
\]
Consequently,
\[
\operatorname{ch}_1^M(F)\cdot K_{\mathcal{Y}}
-
\operatorname{ch}_1^M(E)\cdot K_{\sX}
=
D\cdot K_{\mathcal{Y}}.
\label{eq:canonical-difference}
\]

Rearranging the above gives
\[
\begin{aligned}
\int_{\mathcal{Y}}\Delta^M(F)
-
\int_{\sX}\Delta^M(E)
={}&
2r\,\ell_{\sX}^M(Q_F)
-
2r^2\,\ell_{\sX}^M(Q_{\mathcal{O}})\\
&+
D^2-rD\cdot K_{\mathcal{Y}}.
\end{aligned}
\]
This proves the result.
\end{proof}

\begin{rmk}\label{rem:twisted-resolution}
The same covariance argument shows that
\[
\chi^{\mathrm{tw}}(\mathcal{Y},F)
-
\chi^{\mathrm{tw}}(\sX,E)
=
-\chi^{\mathrm{tw}}(\sX,Q_F).
\label{eq:twisted-resolution}
\]
Thus the difference of the twisted contributions is supported over
the singular locus of $\sX$.
\end{rmk}

\begin{lem}\label{lem:local-estimates}
There exist constants
$B_{\sX}$
depending only on the local singularity types of $\sX$ 
\[
f:\mathcal{Y}\longrightarrow\sX,
\] the minimal representable resolution in the category of DM stacks,
such that, for every reflexive coherent sheaf $E$ of rank $r$ on
$\sX$ and
\[
F=(f^*E)^{**},
\]
the following inequalities hold:
$$\ell_{\sX}^M(R^1f_*F)
\leq
l_{\sX}^M(Q_{\sO})(r+2),$$ and 
$$c_1(f,F)^2 - r.c_1(f,F). K_{\sY}
\leq
B_{\sX}r^2,$$
\end{lem}
\begin{proof}
Let
\[
x_1,\ldots,x_s
\]
be the singular points of $\sX$. Since $\sX$ is a
tame Deligne--Mumford stack, étale locally around $x_i$ we may choose
a quotient presentation
\[
[U_i/G_i]\longrightarrow\sX,
\]
where $U_i$ is a normal affine surface and $G_i$ is a finite linearly
reductive group ( stabiliser of $x_i$ ). 

After etale base change, the resolution $f$ induces
\[
\widetilde f_i:
\widetilde U_i\longrightarrow U_i.
\]
Let $\widetilde F_i$ denote the pullback of $F$ to
$\widetilde U_i$ which because of etale pullback is reflexive. Note that $\tilde U_i$ is the minimal resolution over $U_i.$

Langer's local estimates
for reflexive sheaves on resolutions of normal surfaces apply to
$\widetilde F_i$. In particular, the estimates of
[17, (3.9) and Corollary 3.10] give constants depending only on
$\widetilde f_i$ such that
\[
\ell_{U_i}
\left(
R^1\widetilde f_{i*}\widetilde F_i
\right)
\leq
l_{U_i}^M(Q_{\sO})(r+2),
\]
and
$$c_1(\widetilde f_i,\widetilde F_i)^2 - c_1(\widetilde f_i,\widetilde F_i).K_{\widetilde U_i}
\leq
B_i r^2.$$

Indeed, the following expressions can be computed as follows. We do the computation on the smooth cover $\tilde U_i.$ Let $Z_j,j=1...p $ be the exceptional divisors in the resolution corresponding to one singularity $x_i.$ Let the intersection matrix be denoted by $M=(Z_i.Z_j)$ being the $i,j$-th entry. Note that $A:=-M$ is positive definite. Define $\tilde D$ similarly as above. Then $u_i:=\tilde D. Z_i.$ Denote $u:=(u_i).$ Then, $\tilde D^2=-u^TA^{-1}u.$ Let $K_{\tilde U_i}.Z_i=:k_i,\quad k=(k_i).$ Also, $\tilde D. K_{\tilde U_i}=-u^{T}A^{-1}k.$\par  Hence, $$\tilde D^2-r\tilde D.K_{\tilde U_i} =-(u-(r/2)k)^{T}A^{-1}(u-(r/2)k)+(r^2/4)k^{T}A^{-1}k.$$\par 
One obtains,
$$\tilde D^2-r\tilde D.K_{\tilde U_i}\leq (r^2/4)k^{T}A^{-1}k$$ as $A$ is positive definite. This is how we obtain the explicit constant. \par 
Since étale pullback commutes with $R^1f_*$, and since degrees of
zero-cycles and intersection numbers on the quotient
$[U_i/G_i]$ are obtained from the corresponding quantities on
$U_i$ by division by the fixed degree $|G_i|$, these estimates
descend to the quotient chart.

Summing over the finitely many singular points yields constant
$B_{\sX}$ satisfying estimates in \ref{lem:local-estimates}.
\end{proof}

\begin{prop}
\label{prop:quadratic-resolution-defect}
There exists a constant $C_{\sX}>0$, depending only on the
local singularity types of $\sX$ and on the fixed
birational resolution $f$, such that, for every reflexive coherent
sheaf $E$ of rank $r$ on $\sX$, with
\[
F=(f^*E)^{**},
\]
we have
$$
\int_{\mathcal{Y}}\Delta^M(F)
-
\int_{\sX}\Delta^M(E)\leq
C_{\sX}r^2.$$
\label{eq:quadratic-resolution-defect}

Moreover, $C_{\sX}$ may be chosen as a sum of local
constants
\[
C_{\sX}
=
\sum_{x\in \operatorname{Sing}(\sX)}C_x.
\]
\end{prop}

\begin{proof}
By Lemma~\ref{lem:relative-discriminant},
\[
\begin{aligned}
\int_{\mathcal{Y}}\Delta^M(F)
-
\int_{\sX}\Delta^M(E)
\leq{}&\ 
4r\,
\ell_{\sX}^M
(R^1f_*\mathcal{O}_{\mathcal{Y}})\\
&+
|c_1(f,F)^2-r\,c_1(f,F)\cdot K_{\mathcal{Y}}|.
\end{aligned}
\]

By Lemma~\ref{lem:local-estimates},
\[
2r\,\ell_{\sX}^M(R^1f_*F)
\leq
2l^M_{\sX}(Q_{\sO})r(r+2).
\]

The sheaf
\[
R^1f_*\mathcal{O}_{\mathcal{Y}}
\]
depends only on the fixed resolution. 
Furthermore, the following are determined by the resolution,
\[
|c_1(f,F)^2-r\,|c_1(f,F)\cdot K_{\mathcal{Y}}|
\leq
B_{\sX}r^2.\]
This proves \eqref{eq:quadratic-resolution-defect}.
\end{proof}

\subsubsection{Bogomolov-Gieseker inequality}
Here is our main Bogomolov-Gieseker inequality result. 
\begin{thm}[Bogomolov--Gieseker inequality]
\label{thm_Bogomolov_tame_DM}
Let $\sX$ be a tame normal proper Deligne--Mumford surface stack.
Let
\[
\pi:\sX\longrightarrow X
\]
be its coarse moduli space. Fix a generating sheaf $\Xi$ and a
numerically non-trivial nef Weil divisor $H$ on $X$.

Let $E$ be a $(\Xi,\pi^*H)$-modified slope semistable
torsion-free coherent sheaf of rank $r$ on $\sX$.
The reflexive pullback
\[
F=(f^*E)^{**}
\]
is modified slope semistable with respect to a generating sheaf
on $\mathcal{Y}$ for which the Bogomolov--Gieseker inequality for
smooth tame Deligne--Mumford surfaces applies.

Then there exists a constant $C_{\sX}>0$, depending only
on the singularities and the birational equivalence class of
$\sX$, such that
\[
{
\int_{\sX}\Delta^M(E)
+
C_{\sX}r^2
\geq0.
}
\label{eq:BG-normal-DM}
\]
\end{thm}

\begin{proof}
We first assume that $E$ is reflexive and put
\[
F=(f^*E)^{**}.
\]
By the semi-stability result proved above, $F$ is modified slope
semi-stable with respect to the pulled-back polarization. Since
$\mathcal{Y}$ is smooth, the Bogomolov--Gieseker inequality for
smooth tame Deligne--Mumford surfaces gives
\[
\int_{\mathcal{Y}}\Delta^M(F)\geq0.
\]
Proposition~\ref{prop:quadratic-resolution-defect} implies
\[
\int_{\sX}\Delta^M(E)
\geq
\int_{\mathcal{Y}}\Delta^M(F)
-
C_{\sX}r^2.
\]
Consequently,
\[
\int_{\sX}\Delta^M(E)
+
C_{\sX}r^2
\geq0.
\]

Now let $E$ be torsion-free. Consider the exact sequence
\[
0\longrightarrow E
\longrightarrow E^{**}
\longrightarrow T
\longrightarrow0,
\]
where $T$ is zero-dimensional.

Since $E$ and $E^{**}$ agree in codimension one,
\[
\operatorname{ch}_1^M(E)
=
\operatorname{ch}_1^M(E^{**}).
\]
Moreover,
\[
\operatorname{ch}_2^M(E)
=
\operatorname{ch}_2^M(E^{**})
-
\ell_{\sX}^M(T).
\]
It follows that
\[
\Delta^M(E)
=
\Delta^M(E^{**})
+
2r\,\ell_{\sX}^M(T)
\geq
\Delta^M(E^{**}).
\]

Since taking the reflexive hull does not change the slope,
$E^{**}$ is again modified slope semistable. Applying the
reflexive case to $E^{**}$ gives
\[
\int_{\sX}\Delta^M(E^{**})
+
C_{\sX}r^2
\geq0.
\]
Therefore
\[
\int_{\sX}\Delta^M(E)
+
C_{\sX}r^2
\geq0.
\]
\end{proof}
\begin{rmk}
In the above proof the result holds for characteristic $0$ or stromgly semi-stable in positive characteristics. For semi-stable in characetristic p one needs a Koseki type bound that depends on the birational equivalence class of the singularity of the tame DM stack. We prove a similar result in the stacky case as an upcoming work.  
\end{rmk}
\begin{rmk}
Note that in the above proof we use Bogomolov inequality on the smooth DM stack with respect to a nef class. The proof involves perturbing the nef class with a rational ample class and using Hodge Index. The existence of the ample class is obtained from the fact that the coarse moduli space of $\sY$ is projective.  
\end{rmk}

\subsection{Index-one-cover  Deligne-Mumford surfaces}

We apply the main Bogomolov-Gieseker inequality for a special normal surface Deligne-Mumford stack.  

Let $X$ be a semi-log-canonical surface defined in \cite{Kollar-Shepherd-Barron}. The classification of surface semi-log-canonical singularities was given in   \cite[Theorem 4.24]{Kollar-Shepherd-Barron}. 
If $X$ is normal, then it only has log canonical singularities. 
The surface $X$ is $\qq$-Gorenstein, and the normal singularities only have Kamawata-log-terminal and strictly log canonical singularities.  

Kamawata-log-terminal singularities are quotient singularities. 
If further the surface admits a $\qq$-Gorenstein smoothing, then the quotient singularities are all class $T$-singularities which are a special case of quotient singularities whose index one covers only have ADE singularities. 

\begin{rmk}\label{rmk_minimally_elliptic}
    A class $T$-singularities are either rational double point or two dimensional cyclic quotient singularities of the form 
$$\spec \mathbf{k}[x,y]/\mu_{r^2 s},$$
where $\mu_{r^2 s}=\langle\alpha\rangle$ and there exists a primitive $r^2 s$-th root of unity 
$\eta$ such that the action is given by:
$\alpha(x,y)=(\eta x, \eta^{dsr-1}y)$
and $(d, r)=1$. When $s=1$, these are called Wahl  singularities. 

Its index-one-cover Deligne-Mumford stack is given by 
$$[\tilde Y/\mu_{r }],$$
whose quotient is a $A_{rs-1}$-singularity. Here $\tilde Y \in \mathbb{A}^3$ is given by $xy-z^{sr}$ and the action is given by $$\eta\in \mu_{r},\ \eta.(\ x,\ y,\ z\ ):=(\ \eta x,\  \eta^{-1}y,\  \eta^dw \ ).$$
\end{rmk}

In \cite{Hacking},  the log canonical surface $X$ can be enhanced to a Gorenstein Deligne-Mumford stack 
$$
\pi: \XX\to X
$$
called the index-cone-cover Deligne-Mumford stack.  The stack $\XX$ only has ADE surface singularities, or simple elliptic singularities and cusp singularities  in \cite{Laufer}. 

\begin{defn}\label{defn_minimally_elliptic} 
 A {\em simple elliptic singularity} is a normal Gorenstein surface singularity $(X,x)$ such that the exceptional divisor $Z$ of the 
minimal resolution is a smooth elliptic curve.  

A normal Gorenstein surface singularity $(X,x)$ is called a {\em cusp} if the exceptional divisor $Z$ of the minimal resolution is a cycle of smooth rational curves or a rational nodal curve. 

Let $-Z^2=d>0$, then $d$ is called the degree of the singularity. 
\end{defn}

In general,  the index-one-cover Deligne-Mumford stack 
$\XX$ may contain local charts $[\tilde Z/\mu_r]$, where $(\tilde Z,x)$ is a 
surface ADE, simple elliptic, or cusp singularity, and the cyclic group $\mu_r$ acts on it.  Here $r=2,3,4,6$.   

Theorem \ref{thm_Bogomolov_tame_DM} implies the following result:
\begin{cor}\label{thm_Bogomolov_tame_index_one_cover}
Let $\XX$ be a tame normal index-one-cover surface Deligne-Mumford stack. We fix  a polarization $H$.  
Let E be a $H$-semi-stable torsion free sheaf, then there exists an explicit constant $C_{\XX}$ depending upon the singularities  such that
$$\Delta^M(E)+C_{\XX}r^2\geq 0,$$
\end{cor}

If the normal log canonical surface $X$ is Gorenstein, then $\XX$ only has ADE, or simple elliptic and  cusp singularities. 

\begin{thm}\label{thm_Bogomolov_DM_minimal_Elliptic}
Let $X$ be a  normal Gorenstein log canonical surface.  
Let E be a $H$ semi-stable torsion free sheaf, then there exists an explicit constant $C_{X}$ depending upon only  the degree of the singularities such that
$$\Delta^M(E)+C_{X}r^2\geq 0.$$
\end{thm}
\begin{proof}
    In this case $X$ only has isolated minimally elliptic singularities.  Since $X$ is Gorenstein, the stacky structure is trivial.  Thus,  the singular contribution 
    $\chi_S(X, E)=0$ in (\ref{eq:singular}).  

Let $f: Y\to X$ be the minimal resolution.  From the proof of Theorem \ref{thm_Bogomolov_tame_DM}, 
\begin{align*}
&\int_Y \Delta^M(F) - \int_X \Delta^M(E) = \\
&2r\, h^0(X, R^1 f_* F) - 2r^2\, h^0(X, R^1 f_* \mathcal{O}_{Y}) + c_1(f,F)^2 - r\, c_1(f,F).K_{Y},
\end{align*}
where $F=(f^*E)^{**}$, which is the reflexive hull of $f^*E$.  For the minimal elliptic singularities, the right hand side in the above equality depends on the degree of the singularities.  Therefore, the constant $C_{X}$ depends on the degree. 
\end{proof}

\subsection{Estimates}
For the minimal resolution 
$$
f: Y\to X,
$$
 we try to give some bounds on log canonical Gorenstein singularities for $$C_{X}:=2r\, h^0(X, R^1 f_* F) - 2r^2\, h^0(X, R^1 f_* \mathcal{O}_{Y}) + c_1(f,F)^2 - r\, c_1(f,F).K_{Y}.
 $$ 
This is the bound we obtain from the method of Langer in \cite{Langer5}.
Before we prove some estimates, let us use a lemma.
\begin{lem}
Let $\pi:\sX \to X$ be the coarse moduli map where $\pi$ is isomorphism away from a closed set of codimension at least two. Let us assume $\Xi, \pi^*H$  be the polarization where $\Xi$ is balanced satisfying Condition $(\star)$. Then $E$ semistable on $X$ with respect to ample $H$ if and only if $F=\pi^*E$ modified semistable on $\sX$ with the fixed polarization.
\end{lem}
\begin{proof}
The proof follows from the fact that $\pi$ is isomorphism on the codimension one points. Rest of the proof is routine.  
\end{proof}
Next we compare the Mumford discriminants on the Gorenstein index one cover stack and the coarse moduli normal $\mathbb{Q}$-Gorenstein surface for a semistable sheaf $E$ and its reflexive pullback $F.$ We will use this result to estimate the correction term for T singularities by taking $\XX$ to be the corresponding ADE stacky index one cover.\par 
\begin{lem}
Let $F={\pi^*(E)}^{**}$ be the semistable sheaf on $\sX$ and $E$ reflexive, semi-stable on $X.$ Let $S$ be the set of singular points in $X$ and let $\sX$ be the index one cover DM stack. Then
$$\Delta^M(F)-\Delta^M(E)=2r\big(\sum_{x\in S}\chi_x^{tw}(\sX,F)-r\chi_{x}^{tw}(\sX,\sO_{\sX})\big).$$ 
\end{lem}
\begin{proof}
In the proof we first note that $$c^M_1(F)=\pi^*(c_1^M(E))$$ as $\pi$ is isomorphism in codimension 1. Also note that $K_{\sX}=\pi^*K_X$ as Weil Divisors because of the same reason. The same argument gives us the same rank for both. So we need to compare the $\int_{\sX}c^M_2(F)$ and $\int_{X}c^M_2(E)$ or using Eq.(\ref{mumford discriminant}) one can simplify the above expression to $$\theta_x:=-2r\Bigl(
\chi_0^M(\sX,F)
-r\chi_0^M(\sX,\mathcal{O}_{\sX})
\Bigr)-\Bigl(-2r\Bigl(
\chi_0^M(X,E)
-r\chi_0^M(X,\mathcal{O}_{X})
\Bigr)\Bigr).$$
Note that $$\chi(\sX,F)=\chi(X,\pi_*F)=\chi(X,E)$$ and, $$\chi(\sX,\sO_{\sX})=\chi(X,\sO_X).$$ The rest of the proof follows from the fact that $\chi_0^M(\sX,F)=\chi(X,E)-\chi^{tw}(\sX,F)$ and $\chi_0^M(\sX,\sO_{\sX})=\chi(X,\sO_X)-\chi^{tw}(\sX,\sO_{\sX}).$
\end{proof}

\begin{thm}\label{thm_Bogomolov_CX_lc_singularity}
Let $E$ be a reflexive slope semi-stable sheaf on $X$ with one singular point. We have $C_X\leq 0$ in the following cases. Hence in the following cases $\Delta^M(E)\geq 0.$  
\begin{enumerate}
\item Rational Gorenstein singularities.
\item Minimal Elliptic singularities:  $\rank r,\ d\leq 8/r.$ 
\item T/Wahl singularities: Let $\pi:\XX \to X $ be the index one cover of the T/Wahl singularity. If $E$ is semi-stable reflexive sheaf on $X$ such that $F$ is locally free on $\XX$ then $C_X=0.$
 \end{enumerate}
\end{thm}
\begin{proof}
(1). Rational Gorenstein singularity:
Note that for rational Gorenstein singularities, $C_{X}=0.$ This includes ADE singularities as well and the proof follows from \cite{Langer5}.\par 
(2). Simple Elliptic singularity: 
We compute the bounds for simple elliptic singularity. In this case there is one exceptional curve say $Z$ which is a smooth elliptic curve. 

Note that $F$ is a full vector bundle in the sense of Kahn \cite{Kahn}. Then $F|_{Z}$ is full on $Z.$ Here the exceptional curve is the effective fundamental cycle. From the classification ( \cite{DGK}, Thm 1.2, 1.3 ) we have that $$F|_Z\cong \sO_{Z}^{\oplus n}\bigoplus G.$$ Here $n\geq h^0(Z,G\otimes_{\sO_{Z}}\sO_{Y}(Z)|_{Z})$ and $H^1(Z,G)=0.$ Also we have $G$ is generically generated on $Z.$ On applying Formal Function theorem, we have $$h^1(Z,F|_Z)= h^0(X, R^1 f_* F).$$ This boils down to $$H^1(Z,F|_Z)=n\leq r.$$ \par  
Let us compute the term $D^2-rD.K_Y.$ Let $D=aZ,\ a\in \mathbb{Q}$ as there is only one exceptional irreducible divisor and $D$ is supported on $Z.$ Thus $D.Z=-ad.$ Also let us denote $$b:=\deg(G)=c_1^M(F).Z=D.Z=-ad.$$ This implies $$a=-b/d.$$
Using adjunction for the smooth elliptic curve one obtains
$$D^2-rD.K_Y=-b^2/d+rb.$$ The rest follows from the fact $$C_X=2r(n-r)+rb-b^2/d$$
$$=2r(n-r)+r^2d/4-(b-rd/2)^2/d$$
$$\leq\  2r(n-r)+r^2d/4.$$ Note that when $n=r,\ G=0$ implies $b=0.$ In this case $C_X=0.$\par  
In particular, for smoothable simple elliptic singularity $-d\leq 9.$ So for $\rank =2,\ -d\leq 4,$ we have that $C_X$ can be negative. Hence $C_X=0$ suffices.\par
A similar analysis for $\rank = 3,4\ -d\leq 2,$ shows that $\ C_X=0$ works. In particular for $n\neq r$ and $rd\leq 8,\ C_X=0$ suffices. \par 
Cusp singularities: Next we try the same computation for cusp singularities. Note that this singularity behaves cohomologically like elliptic singularities. In particular, if the exceptional curve is Z, then the canonical divisor $w_Z\cong \sO_Z.$ The rest of the claim has the same ideas of proof.\par 
(3). T/Wahl singularities: In this case we first note that $\tilde Y:=V(f)=V( xy-z^{rs})\subset \mathbb{A}^3$ is the etale local index one open cover corresponding to the singular point of the $T$ singularity on the coarse moduli space. Note that $f:=xy-z^{rs}$ is $\mu_r$ invariant. One obtains,
$$0 \to \sO_{\mathbb{A}^3}\to \sO_{\mathbb{A}^3}\to i_*\sO_{\tilde Y}\to 0.$$ The first map is multiplication by $f,$ the short exact sequence is equivariant and hence $$[i_*\sO_{\tilde Y}]=0 \in K_0^{\mu_r}(\mathbb{A}^3).$$
We have $i:\tilde Y \to \mathbb{A}^3$ be the embedding. Next we have induced $i^g:(\tilde Y)^g \to (\mathbb{A}^3)^g$ for some $g\neq 1.$ Note that this is just the identity map between two closed points. From Riemann Roch we have,
\[\begin{tikzcd}
K^{\mu_{r}}_0(\tilde Y)_{m_g}\arrow{r}{\tau^g_{\tilde Y}} \arrow[swap]{d}{i_*} & CH_*^{\mu_r}(pt)\otimes \mathbb{C} \arrow{d}{i^g_*} \\
K_0^{\mu_r}(\mathbb{A}^3)_{m_{g}}\arrow{r}{\tau^g_{\mathbb{A}^3}} & CH^{\mu_r}_*(pt)\otimes \mathbb{C}.
\end{tikzcd}
\]
This implies $\tau_{\mathbb{A}^3}^g([\sO_{\tilde Y}])=0.$ Here $m_g$ is the maximal ideal in the representation ring corresponding to $g\neq 1.$ Hence $\tau^g_{\tilde Y}([\sO_{\tilde Y}])=0.$\par Since $E$ is locally free, $\tau^g_{\tilde Y}([F])=0$ from the Riemann Roch module property. Thus the twisted contribution vanishes. Since $F$ is locally free and semi-stable, $\Delta^M(F)\geq 0.$ Thus $\Delta^M(E)\geq 0.$
\end{proof}
Next we give an application of the above results for moduli space of slope semi-stable sheaves on log canonical surfaces.
\begin{cor}\label{ref:cartier}
Consider a normal projective surface $X$ with one minimally elliptic singular point and assume $E$ is reflexive semi-stable torsion free sheaf with Cartier determinant. Then $d\leq 7,\ \Delta^M(E)=0$ implies $E$ is locally free.
\end{cor}
\begin{proof}
We prove it for simple elliptic. Let $i_*\sO_Z$ be the summand on restricting $F$ to $Z.$ Given,
$$ 0 \to F' \to F \to i_*\sO_Z\to 0 $$ implies, $$\Delta^M(F)-\Delta^M(F')=d.$$ Further we have, $\Delta^M(E)$ equals to $$\Delta^M(F)+4(2-n)-D^2+2 D.(-Z)=\Delta^M(F)+4s+a^2d+2ad.$$ Note that $a\in \mathbb{Z}$ and $s:=2-n.$\par 
$E$ being reflexive, one obtains $s=1,2$ as only choices. 
For $s=1,$ note that $\Delta^M(E)=\Delta^M(F)+4+ad(a+2)$ admits a minimum when $a=-1.$ Thus $$\Delta^M(E)=\Delta^M(F')+4\geq 4.$$ Thus we arrive at a contradiction. \par 
For $s=2,$ we have, $$\Delta^M(E)=\Delta^M(F)+8-d+d(a-1)^2.$$ Thus $d\leq 7,$ enforces, $s=0$ when $\Delta^M(E)=0.$ Hence $E$ is locally free.
\end{proof}

\begin{cor}\label{cor_Bogomolov_moduli_space}
Consider $\sM:=M^{ss}(2,c_1,\chi)$ the moduli space of torsion free semi-stable sheaves on a normal projective surface with one minimally elliptic singularity at a point $p$ of rank $2$ and fixed Euler characteristic ( note that this fixed Mumford discriminant ) with trivial determinant. Let $d\leq 11$ be the degree of the singularity. Then the following holds:
\begin{enumerate}
    \item If $c_1=0,\ \chi \geq 2\chi(\sO_X)+1,$ then $\sM$ is empty.
    \item If $c_1=0,\ 2\chi(\sO_X)=\chi$ then the closed points in $\sM$ are locally free.
    \item Assume that $X$ is Gorenstein, with $-K_X$ ample or trivial. Then, the closed points of $M^{s}(2,c_1,\chi)$ that are locally free, are smooth of dimension $Ext^1(E,E)_0=\Delta^M(E)-3\chi(\sO_X)$. In particular, $M^s(2,0,2\chi(\sO_X))$ is empty. 
\end{enumerate}
\end{cor}
\begin{proof}
Using the formula in \ref{mumford discriminant}, the proof proceeds. Note that $$\int_{X}\Delta^M(E)=8\chi(\sO_X)-4\chi\geq 0.$$ In particular the condition shows $\Delta^M(E)\leq -4.$\par
Using the proof of \ref{ref:cartier} for $d\leq 11,$ one obtains, $$\Delta^M(E)=\Delta^M(F)+8-d+d(a+1)^2\geq -3.$$ Hence we arrive at a conclusion that the moduli space is empty. This implies the first condition. \par 
\item(2) Note that $\Delta^M(E)=0$ in this case. If $E$ is torsion free then $E^{\vee\vee}$ be the reflexive hull. Then $r,c_1$ stay the same. Also if $E$ is semi-stable then so is the reflexive hull. In that case $\Delta^M(E)=\Delta^M(E^{\vee\vee})+4l(Q)$ where $Q=E^{\vee\vee}/E.$ This imlies $\Delta^M(E)$ is always positive. Thus $E$ has to be reflexive. \par 
Assume $E$ is strictly reflexive at the singularity. Note that $$0\to F'\to F\to i_*\sO_Z\to 0 $$ be the exact sequence obtained by restricting to the trivial summand on the restriction of $F$ to the exceptional cycle. Note that $f^*H.Z=0$ implies that with respect to the nef and big divisor $f^*H$ ( $H$ is ample on $X$ ) both $F$ and $F'$ are semi-stable as they have the same slope. One obtains,
$$\Delta^M(F')-\Delta^M(F)=-2nD.Z-n(r-n)Z^2.$$
Also, from \ref{lem:relative-discriminant} one obtains $$\Delta^M(F)-\Delta^M(E)
=2rn-2r^2+D^2+rD.Z.$$
Now one computes,
$$\Delta^M(E)-\frac{(\Delta^M(F)+\Delta^M(F'))}{2}
=2r(r-n)-D^2-(r-n)D.Z+\frac{n(r-n)}{2}Z^2\\
$$
Using $s=(r-n),$ one simplifies the above expression using $Z^2=-d$ into 
$$\Delta^M(E)=\frac{\Delta^M(F)+\Delta^M(F')}{2}+2rs-D^2-sD.Z+ns(-d)/2.$$ One observes further, after completing square the following expression
$$(2rs+s^2(-d)/4-nsd/2)\\   =2rs-(d/4)(s^2+2(r-s)s)\\    =2rs-s^2+s^2+s(2r-s)(-d)/4 $$  
determines the minimum value of $\Delta^M(E).$\par  Now observing that discriminant of $F,F'$ are positive, if $d\leq 4,$ then the minimum value of $$-(D-sZ/2)^2+s^2+(1-d/4)s(2r-s)$$ is given by $s^2.$\par 
If $s=0$ one obtains $b=0.$ Using \cite{DGK} ( Thm 1.2, Thm 1.3 )  this implies that $E$ is locally free. Hence $s\geq1.$ This contradicts the assumption on $\chi.$
\item(3) Let $E$ be locally free and stable. Using standard deformation theory and using $\chi(\sO_X)>0$ we see the rest.
\end{proof}
\begin{rmk}
Every semi-stable torsion free sheaf on $X$ with a minimal elliptic singularity with $d\leq 4$ we have
$$\Delta^M(E)\geq 2rl(E^{\vee\vee}/E)+\sum_{x}s_x^2$$ where $x$ varies over singular points.
\end{rmk}
\begin{rmk}
Assume $X$ is Gorenstein with $-K_X$ ample or trivial. Let $E$ be rank r, stable and locally free. Then $\Delta^M(E)\geq (r^2-1)\chi(\sO_X).$ Since $\chi(X,\chi(\sO_X))>0,$ we have a positive discriminant which is at least 3 when $r>1$.
\end{rmk}
\section{Family of Bridgeland stability conditions}\label{sec_Bridgeland}

In this section we construct the family of Bridgeland stability conditions on a flat family $f: \XX\to T$ of index-cone-cover or lci-cover Deligne-Mumford surfaces defined in \cite{Hacking} and \cite{Jiang_virtual}. We work in characteristic zero in this section. 

\subsection{Bridgeland stability condition}\label{subsec_Bridgeland_stability}

For a normal surface Deligne-Mumford stack $\sX$ over an algebraically closed field $\mathbf{k}$, let $\pi: \sX\to X$ be the coarse moduli space.   We fix a polarization $H$, and a $\rr$-Weil divisor $B$. Using the constant in Theorem \ref{thm_Bogomolov_tame_DM},  we define 
\begin{equation}\label{eqn_central_charge}
    Z_{H,B}(E):=-\int_{\sX}e^{-(B+iH)}\ch^M(E)+\frac{C_{\sX}}{2}\ch_0^{M}(E).
\end{equation}
Note that 
$$
e^{-(B+iH)}\ch^M(E)=\ch_2^M(E)-\ch_1^M(E)\cdot (B+iH)+\frac{1}{2}\ch_0^M(E)(B+iH)^2. 
$$

The $H$-slope is given by 
$$
\mu_{H}(E)=\frac{\ch_1^M(E)\cdot H}{\ch_0^M(E)}.
$$
We use $H$-slope  to define torsion pairs. The $H$-slope 
$\mu_{H}(E)$ can be used to define slope $H$-(semi)stable torsion free sheaves on $\sX$.

Let $E$ be a coherent sheaf on $\sX$. Then there is a unique Harder-Narasimhan filtration 
$$
E_0\subset E_1\subset\cdots\subset E_n=E
$$
where $E_0$ is torsion, and all the quotients $E_i/E_{i-1}, i=1,\cdots, n$ are torsion free $H$-slope semistable. 
Let 
$$
\mu_{\min, H}(E)=\mu_H(E_n/E_{n-1})<\cdots<\mu_H(E_1/E_0)=\mu_{\max,H}(E).
$$
In the case that $E$ is torsion, 
$\mu_{\min, H}(E)=+\infty$.  Let 
$$
\sT_{H,B}:=\{E\in \Coh(\sO_{\sX}): \mu_{\min, H}(E)>B\cdot H\}
$$
and 
$$
\sF_{H,B}:=\{E\in \Coh(\sO_{\sX}): E \text{~is torsion free and~} \mu_{\max, H}(E)\le B\cdot H\}.
$$
Then $(\sT_{H,B}, \sF_{H,B})$ is a torsion pair.  The tilted abelian category is given by 
$$
\Coh^{H,B}(\sX):=\langle\sF_{H,B}[1], \sT_{H,B}\rangle\subset D^b(\sO_{\sX}).
$$

We have
\begin{thm}\label{thm_Bridgeland_stability}
    The pair $(Z_{H,B}, \Coh^{H,B}(\sX))$ determines a Bridgeland stability function on $\Coh^{H,B}(\sX)$. 
\end{thm}
\begin{proof}
    The method in \cite[Theorem 4.1]{Langer5} works in this setting. 
\end{proof}

Let $B_*(\sX)=Z_*(\sX)/\text{algebraic equivalence}$. 
As in \cite[\S 4]{Langer5}, let $\Lambda$ be the lattice defined as the image of the homomorphism 
$$
K_0(\sX)\to B_*(\sX)\to B_*(\sX)/\text{Torsion}=\zz\oplus N(\sX)\oplus\zz.
$$
Let $V=\Lambda\otimes \rr$. 
Then the quadratic from $Q: V\to \cc$ is given by
\begin{equation}\label{eqn_quadratic_form}
Q(\alpha)=\int_{\sX}\Delta^M(\alpha)+C_{\sX}r^2+A((\ch_1^M(\alpha)-rB)\cdot H)^2.
\end{equation}
Note that such a positive $A\in \mathbb{Z}$ can be appropriately chosen so that the above quadratic form is positive on semi--stable objects in the tilted heart.
Using this quadratic form $Q$ in (\ref{eqn_quadratic_form}), we can check the support property of the geometric Bridgeland stability condition 
$(Z_{H,B}, \Coh^{H,B}(\sO_{\sX}))$. 

The Bridgeland stability condition 
$(Z_{H,B}, \Coh^{H,B}(\sO_{\sX}))$ is also given by 
the Bridgeland stability  
$(Z_{H,B}, \sP)$, where $\sP$ is a slice of the derived category $D^b(\sO_{\sX})$, which is determined by the heart  $\Coh^{H,B}(\sO_{\sX})$. This is the original definition in \cite{Bridgeland}. 
\begin{rmk}
The role of the generating sheaf is hidden in the definition of the slopes and the construction of the tilted heart. Balancedness of the generating sheaf removes it from the expressions.    
\end{rmk}
\subsection{Family version}\label{subsec_Bridgeland_family}

Let $f: \XX\to T$ be a flat family of normal index-one-cover Deligne-Mumford stacks or normal lci-cover Deligne-Mumford stacks over log canonical surfaces. 

Recall that, from \cite[Definition 1.1]{BLMNPS}, 
a collection of  stability conditions
$$
\sigma = (\sigma_t = (Z_t, \sP_t))_{t\in T}
$$
on the fibers is a stability condition on Db(X) over S if it satisfies the following conditions:
\begin{enumerate}
    \item  The central charge is locally constant in families of objects.
    \item Geometric stability is open in families of objects.
    \item After base change $C\to T$ to any Dedekind scheme $C$, the stability conditions $\sigma_{C}$ on the
fibers over $C$ are induced by a HN structure on $D^b(\sO_{\sX_{C}})$.
\item Each stability condition $\sigma_t$ satisfies the support property, an inequality on classes of semi-
stable objects, in a form that is uniform across all fibers.
\item The set of semistable objects in the fibers of $\sX\to T$ satisfies a boundedness condition.
\end{enumerate}

Now for the flat family 
$$
f: \XX\to T
$$
of normal index-one-cover Deligne-Mumford surfaces,  we let 
$$
\sigma_t=(Z_t^{H_t,B_t}, \Coh_t^{H_t, B_t}(\sO_{\XX_t}))
$$
where we 
fix a polarization $H_t$,  a $\rr$-Weil divisor $B_t$ for each fiber $\XX_t$, and the charge
 \begin{equation}\label{eqn_central_charges}
    Z_{H_t,B_t}(E):=-\int_{\sX_t}e^{-(B_t+iH_t)}\ch^M(E)+\frac{C_{\sX_t}}{2}\ch_0^{M}(E).
 \end{equation}
Then we have 

\begin{thm}\label{thm_family_Bridgeland}
The data 
$
\sigma_t=(Z_t^{H_t,B_t}, \Coh_t^{H_t, B_t}(\sO_{\XX_t}))
$
defines a family of Bridgeland stability conditions for $f:\XX\to T$.
\end{thm}
\begin{proof}
We check the above five conditions for the stability conditions. We follow the proof of \cite{LiuM} ( Thm 9.25 ) generalizing the results of \cite{BLMNPS}. (1) follows from the central charges in (\ref{eqn_central_charges}). The flat family $E_t,t\in T$ and constancy of Hilbert polynomials enforce the local constancy.  (2) is from properties of families of objects in $D^b(\sO_{\sX_t})$.  (3) is clear from the argument in \cite{BLMNPS}. (4) is from the quadratic form $Q$ in (\ref{eqn_quadratic_form}).
(5) is from the boundedness of semi-stable objects proved in \cite{Langer}. 
\end{proof}




\subsection*{}

\end{document}